\documentclass[11pt]{amsart}%
\usepackage{amsmath,amssymb,amsfonts}
\usepackage{amsmath}
\usepackage{amsfonts}
\usepackage{amssymb}
\usepackage{graphicx}%
\providecommand{\U}[1]{\protect\rule{.1in}{.1in}}
\newtheorem{theorem}{Theorem}[section]
\newtheorem{lemma}[theorem]{Lemma}
\newtheorem{proposition}[theorem]{Proposition}
\newtheorem{corollary}[theorem]{Corollary}
\theoremstyle{remark}
\newtheorem{remark}[theorem]{Remark}
\numberwithin{equation}{section}
\begin{document}
\title[Densities related to Askey--Wilson weights]{On some probability densities related to Askey--Wilson weights}
\author{Pawe\l \ J. Szab\l owski}
\address{Department of Mathematics and Information Sciences, Warsaw University of
Technology, ul. Koszykowa 75, 00-662 Warsaw, Poland}
\email{pawel.szablowski@gmail.com}
\date{December 2026}

\begin{abstract}
We study probability densities obtained by multiplying or dividing the
semicircle density by finite or infinite products with geometrically related
parameters. We derive explicit normalizing constants and Chebyshev moments for
the finite reciprocal products and their infinite limits. For the reciprocal
linear-factor product, both the normalizing constant and all Chebyshev moments
are expressed through a single family of basic hypergeometric series. The
corresponding coefficients for the quadratic products are identified with
combinations of modified Jackson $q$-Bessel functions. We also give a
quadratic connection formula for continuous $q$-Hermite polynomials and an
alternating convolution for their auxiliary inverse family. The finite
orthogonal polynomials are obtained as Bernstein--Szeg\H{o} specializations of
generalized Kesten--McKay weights. Classical summations, including Andrews'
terminating $q$-Watson sum, are identified explicitly. The direct-product
Chebyshev expansion is compared with an auxiliary-polynomial expansion, whose
additional convergence condition cannot in general be omitted.

\end{abstract}
\maketitle

\section{Introduction}

\label{sec:introduction}

Products associated with the continuous $q$-Hermite and Askey--Wilson
polynomials provide explicit examples of positive weights and useful
expansions of probability densities. Their generating functions connect
orthogonal polynomials with basic hypergeometric series; see
\cite{IA,KLS,GR,Szab22}. A related approach expands one density in polynomials
orthogonal with respect to another and then uses the coefficients to calculate
moments or connection coefficients \cite{Szablowski2010(1),Szab13}.

In this paper the reference density is the semicircle density $\rho
(x)=2\sqrt{1-x^{2}}/\pi$ on $[-1,1]$. Its orthogonal polynomials are the
Chebyshev polynomials $U_{m}$. We consider the factors $v(x|a)=1-2ax+a^{2}$
and $l(x|a)=(1+a)^{2}-4ax^{2}$, and the three types of weights
\[
\frac{\rho(x)}{\prod_{j=0}^{n-1}v(x|\beta q^{j})},\qquad\frac{\rho(x)}%
{\prod_{j=0}^{n-1}l(x|\beta q^{j})},\qquad\rho(x)\prod_{j=0}^{n-1}l(x|\beta
q^{j}),
\]
together with their infinite-product counterparts. For real $|q|<1$ and
$|\beta|<1$, these weights are positive and integrable. The question is to
calculate their normalizing constants and Chebyshev moments in forms that
retain the geometric structure of the parameters. For the finite reciprocal
products we also describe the associated orthogonal polynomials.

The finite weights belong to established classes. Generalized Kesten--McKay
distributions with unrelated parameters were studied in \cite{Szab-Kes}, while
the orthogonal polynomials for reciprocal polynomial modifications of the
semicircle weight are covered by the Bernstein--Szeg\H{o} construction
\cite{Szego39,GI}. The geometric specialization considered here makes it
possible to write their coefficients using finite $q$-products and then to
pass to infinite products. The problem is therefore one of explicit evaluation
and comparison within these classes, rather than the construction of a new
general class of orthogonality measures.

The main results give the following description of this specialization.
Theorem \ref{finite} gives normalizing constants and all Chebyshev moments for
the two finite reciprocal-product families. Theorem \ref{OP} gives the
corresponding finite orthogonal-polynomial formulas with their degree ranges.
For the infinite reciprocal linear-factor product, Theorem \ref{Kinf}
expresses the normalizing constant and every Chebyshev moment through the same
family $J_{m}$ of ${}_{2}\phi_{1}$ series. The reciprocal quadratic-factor
product is treated by the coefficients $\chi_{k}$, while Theorem \ref{Winf}
expresses the direct-product normalization and moments through the
coefficients $A_{n}$. These formulas also provide explicit representations of
the coefficients arising in the finite-to-infinite passage.

The coefficient functions have standard special-function interpretations. The
functions $u_{k}$ and $\chi_{k}$ are combinations of modified Jackson
$q$-Bessel functions of the first kind, and $A_{n}$ is related to the second
kind in the normalization of \cite{OR}. We retain their series forms to make
the dependence on the parameters and the limiting cases explicit. The
Chebyshev expansion of the direct product is also compared with an expansion
in the auxiliary inverse $q$-Hermite family. The latter requires $|\beta
|^{2}<|q|$; an evaluation at $x=0$ shows why this restriction cannot in
general be removed. Thus an identity of formal or finite expressions must be
distinguished from a convergent infinite polynomial expansion.

Several ingredients are classical and are stated with their sources. In
particular, the finite summation in Proposition \ref{Watson} is a
specialization of Andrews' terminating $q$-Watson sum \cite{Andrews76,NISTT}.
Gauss' finite sum, Jacobi's triple product, and a Durfee-rectangle identity
account for the corresponding finite and theta specializations. These
identities are used as tools; the focus of the paper is their application to
the normalized product weights and the comparison of the resulting coefficient
formulas. This also distinguishes the present calculation from the broader
account of the Askey--Wilson scheme and its probabilistic applications in
\cite{Szab22}.

In this paper, Section \ref{sec:notation} fixes the notation and recalls the
standard identities. Section \ref{sec:identities} collects the finite
identities used in the proofs. Section \ref{sec:chebyshev} derives the product
expansions and identifies their coefficients. Section \ref{sec:finite} treats
the finite probability densities and their orthogonal polynomials. Section
\ref{sec:infinite} gives the normalized infinite-product densities and their
Chebyshev moments.

\section{Notation and standard identities}

\label{sec:notation}

In the probability statements, $q$ and $\beta$ are real and satisfy $-1<q<1$
and $|\beta|<1$. The variable $x$ belongs to $[-1,1]$. All densities are
defined to be zero outside this interval. Algebraic identities may also be
used for complex parameters wherever their denominators are nonzero.
Infinite-product identities require $|q|<1$. Statements involving $q^{-1}$ are
first interpreted for $q\neq0$. We do not include $q=1$ in the
infinite-product statements; any limiting probability model at
$q\longrightarrow1^{-}$ requires a separate analysis.

For $n\geq0$ write
\[
(a;q)_{n}=\prod_{j=0}^{n-1}(1-aq^{j}),\qquad(a_{1},\ldots,a_{r};q)_{n}%
=\prod_{j=1}^{r}(a_{j};q)_{n},
\]
where an empty product is one. We also write $(a)_{n}=(a;q)_{n}$ when the base
is clear. For $0\leq k\leq n$,
\[
\left[
\begin{array}
[c]{c}%
n\\
k
\end{array}
\right]  _{q} =\frac{(q;q)_{n}}{(q;q)_{k}(q;q)_{n-k}},
\]
and the coefficient is zero for other integer $k$. At exceptional bases this
expression is interpreted as a Gaussian polynomial. In particular, it equals
$\binom nk$ at $q=1$ and equals one at $q=0$ for admissible indices. We use
$\lfloor t\rfloor$ for the greatest integer not exceeding $t$. The
$q$-integers and factorials are
\[
[0]_{q}=0,\quad[n]_{q}=1+q+\cdots+q^{n-1},\quad[n]_{q}!=\prod_{j=1}^{n}%
[j]_{q},\quad[0]_{q}!=1.
\]
Thus $(q;q)_{n}=(1-q)^{n}[n]_{q}!$. At $q=0$, $(a;0)_{n}=1-a$ for $n\geq1$; at
$q=1$, $(a;1)_{n}=(1-a)^{n}$.

The elementary reversal and splitting formulas are
\begin{align}
(a;q^{-1})_{n}  &  =(-a)^{n}q^{-\binom n2}(a^{-1};q)_{n}, \qquad a
q\neq0,\label{in1}\\
(a;q)_{n}(-a;q)_{n}  &  =(a^{2};q^{2})_{n},\label{in2}\\
(a;q^{2})_{n}(aq;q^{2})_{n}  &  =(a;q)_{2n}. \label{in3}%
\end{align}
In particular,
\begin{align}
\left[
\begin{array}
[c]{c}%
n\\
j
\end{array}
\right]  _{q^{-1}}  &  =q^{j(j-n)}\left[
\begin{array}
[c]{c}%
n\\
j
\end{array}
\right]  _{q},\label{q-1bin}\\
(q^{-1};q^{-2})_{n}  &  =(-1)^{n}q^{-n^{2}}(q;q^{2})_{n}. \label{DF-2}%
\end{align}
Also $(a;q)_{k}(aq^{k};q)_{\infty}=(a;q)_{\infty}$. The two Euler identities
and their finite analogues are
\begin{align}
\frac1{(t;q)_{\infty}}  &  =\sum_{k\geq0}\frac{t^{k}}{(q;q)_{k}}%
,\qquad|t|<1,\label{binT}\\
(t;q)_{\infty}  &  =\sum_{k\geq0}\frac{(-1)^{k}q^{\binom k2}t^{k}}{(q;q)_{k}%
},\label{naw}\\
\frac1{(t;q)_{n+1}}  &  =\sum_{j\geq0} \left[
\begin{array}
[c]{c}%
n+j\\
j
\end{array}
\right]  _{q} t^{j},\qquad|t|<1,\nonumber\\
(t;q)_{n}  &  =\sum_{j=0}^{n}(-1)^{j}q^{\binom j2} \left[
\begin{array}
[c]{c}%
n\\
j
\end{array}
\right]  _{q} t^{j}.\nonumber
\end{align}
These standard identities can be found in \cite{GR,NISTT}.

We use the conventional basic hypergeometric normalization
\begin{equation}
{}_{r}\phi_{s}\left(
\begin{array}
[c]{c}%
a_{1},\ldots,a_{r}\\
b_{1},\ldots,b_{s}%
\end{array}
;q,z\right)  =\sum_{j\geq0}\frac{(a_{1},\ldots,a_{r};q)_{j}}{(q,b_{1}%
,\ldots,b_{s};q)_{j}} \left(  (-1)^{j}q^{\binom j2}\right)  ^{1+s-r}z^{j}.
\label{phi-def}%
\end{equation}
A numerator parameter $q^{-N}$ specifies termination at $j=N$.

Put
\begin{align}
v(x|a) &  =1-2ax+a^{2},\label{vxa}\\
l(x|a) &  =(1+a)^{2}-4ax^{2}=v(2x^{2}-1|a),\label{lsa}\\
w(x,y|a) &  =(1-a^{2})^{2}-4axy(1+a^{2})+4a^{2}(x^{2}+y^{2}).\label{wxya}%
\end{align}
$i$ will denote imaginary unit, unless otherwise clearly stated. For
$x=\cos\theta$ and $y=\cos\phi$,
\begin{align*}
(ae^{i\theta},ae^{-i\theta};q)_{\infty} &  =\prod_{j\geq0}v(x|aq^{j}),\\
(ae^{2i\theta},ae^{-2i\theta};q)_{\infty} &  =\prod_{j\geq0}l(x|aq^{j}),\\
(te^{i(\theta+\phi)},te^{i(\theta-\phi)},te^{-i(\theta-\phi)},te^{-i(\theta
+\phi)};q)_{\infty} &  =\prod_{j\geq0}w(x,y|tq^{j}).
\end{align*}

Write $\rho(x)=2\sqrt{1-x^{2}}/\pi$. The Chebyshev polynomials of the second
kind satisfy
\[
U_{0}(x)=1,\quad U_{1}(x)=2x,\quad2xU_{n}(x)=U_{n+1}(x)+U_{n-1}(x),
\]
with $U_{-1}=0$, and
\begin{equation}
\int_{-1}^{1}U_{n}(x)U_{m}(x)\rho(x)\,dx=\delta_{nm}. \label{Uorth}%
\end{equation}
For use in finite connection formulas, extend the convention by $U_{-r-2}%
=-U_{r}$ for $r\geq0$. For real $x\in[-1,1]$ and $|a|<1$,
\begin{equation}
\frac1{v(x|a)}=\sum_{k\geq0}a^{k}U_{k}(x),\qquad\frac{1+a}{l(x|a)}=\sum
_{k\geq0}a^{k}U_{2k}(x). \label{Ugen}%
\end{equation}

The continuous $q$-Hermite polynomials are normalized by
\begin{equation}
h_{0}(x|q)=1,\quad h_{1}(x|q)=2x,\quad h_{n+1}(x|q)=2xh_{n}(x|q)-(1-q^{n}%
)h_{n-1}(x|q).\label{hrec}%
\end{equation}
Define the auxiliary polynomials for $q\neq0$ by
\begin{equation}
b_{n}(x|q)=(-1)^{n}q^{\binom{n}{2}}h_{n}(x|q^{-1}).\label{bdef}%
\end{equation}
They were first defined in \cite{bms} and and their role within the family of
Askey-Wilson polynomials was studied. Equivalently, they satisfy the
polynomial recurrence
\[
b_{0}=1,\quad b_{1}=-2x,\quad b_{n+1}=-2xq^{n}b_{n}+q^{n-1}(1-q^{n}%
)b_{n-1}\quad(n\geq1).
\]
This recurrence defines the continuation at $q=0$. The generating functions
are
\begin{align}
\frac{1}{\prod_{j\geq0}v(x|tq^{j})} &  =\sum_{n\geq0}\frac{t^{n}}{(q;q)_{n}%
}h_{n}(x|q),\qquad|t|<1,\label{genhn}\\
\prod_{j\geq0}v(x|tq^{j}) &  =\sum_{n\geq0}\frac{t^{n}}{(q;q)_{n}}%
b_{n}(x|q).\label{genbn}%
\end{align}
The second series is entire in $t$ for fixed $x$ and $|q|<1$. The polynomials
$h_{n}$, not $b_{n}$, are orthogonal with respect to
\begin{equation}
f_{N}(x|q)=\rho(x)(q;q)_{\infty}\prod_{j=1}^{\infty}l(x|q^{j}).\label{fN}%
\end{equation}
Their squared norms are $(q;q)_{n}$. Standard references for these
normalizations are \cite{KLS,IA,Szab-rev,Szab22}. The useful expansion
\begin{equation}
f_{N}(x|q)=\rho(x)\sum_{j\geq0}(-1)^{j}q^{j(j+1)/2}U_{2j}(x)\label{rozfN}%
\end{equation}
is given, after rescaling, in \cite{Szablowski2009}.

We also recall the even generating function
\begin{equation}
\frac1{\prod_{j\geq0}l(x|\gamma q^{j})} =\frac{(\gamma;q)_{\infty}^{2}%
}{(\gamma^{2};q)_{\infty}} \sum_{k\geq0}\frac{\gamma^{k}h_{2k}(x|q)}%
{(q;q)_{k}(\gamma;q)_{k+1}}, \qquad|\gamma|<1. \label{genh2n}%
\end{equation}
See \cite{Szab22}, equation (3.7).

\section{Auxiliary finite identities}

\label{sec:identities}

We first collect the finite identities used in the product expansions. The
classical summations are distinguished from the connection and convolution
formulas needed for the auxiliary polynomial family.

\begin{lemma}
[Gauss' finite sum and its reversed form]\label{DF} For every $n\geq0$, as
polynomial identities in $q$,
\begin{align}
(q;q^{2})_{n}  &  =\sum_{j=0}^{2n}(-1)^{j} \left[
\begin{array}
[c]{c}%
2n\\
j
\end{array}
\right]  _{q},\label{DF1}\\
&  =\sum_{j=0}^{2n}(-1)^{n-j}q^{(n-j)^{2}} \left[
\begin{array}
[c]{c}%
2n\\
j
\end{array}
\right]  _{q},\label{DF2}\\
&  =\sum_{j=-n}^{n}(-1)^{j}q^{j^{2}} \left[
\begin{array}
[c]{c}%
2n\\
n-j
\end{array}
\right]  _{q}. \label{DF3}%
\end{align}

\end{lemma}

\begin{proof}
Equation (\ref{DF1}) is DLMF 17.2.40 \cite{NISTT}. Replace $q$ by $q^{-1}$ and
use (\ref{q-1bin}) and (\ref{DF-2}); multiplication by $(-1)^{n}q^{n^{2}}$
gives (\ref{DF2}). Reindexing gives (\ref{DF3}). Polynomial continuation
includes $q=0$.
\end{proof}

\begin{remark}
For $|q|<1$, the limit of (\ref{DF3}) is
\begin{equation}
\sum_{j=-\infty}^{\infty}(-1)^{j}q^{j^{2}} =\theta_{4}(0,q) =(q;q)_{\infty
}(q;q^{2})_{\infty}=(q^{2};q^{2})_{\infty}(q;q^{2})_{\infty}^{2}.
\label{theta4}%
\end{equation}
The limiting passage follows from a uniform bound on the Gaussian coefficients
and summability of $|q|^{j^{2}}$. Equation (\ref{theta4}) is the corresponding
specialization of Jacobi's triple product.
\end{remark}

\begin{lemma}
[Quadratic connection and alternating convolution]\label{quad} For generic $q$
and $n\geq0$,
\begin{equation}
\sum_{j=0}^{n}\frac{(-1)^{j}h_{2(n-j)}(x|q)}{(q;q)_{j}(q^{2};q^{2})_{n-j}%
}=\frac{h_{n}(2x^{2}-1|q^{2})}{(q^{2};q^{2})_{n}}. \label{QU}%
\end{equation}
The alternating convolution of the auxiliary family vanishes in odd degree. In
even degree, put
\[
S_{m}(x|q)=\sum_{j=0}^{2m}(-1)^{j}\left[
\begin{array}
[c]{c}%
2m\\
j
\end{array}
\right]  _{q}b_{j}(x|q)b_{2m-j}(x|q).
\]
Then
\begin{gather}
S_{m}(x|q)=\sum_{k=0}^{m}(-1)^{m-k}b_{2m-2k}(x|q)q^{-(m-k)^{2}+k(k-3)/2}%
\frac{(q;q)_{2m}}{(q;q)_{k}(q^{2};q^{2})_{m-k}},\label{s1}\\
S_{m}(x|q)=(q;q^{2})_{m}b_{m}(2x^{2}-1|q^{2}),\label{s2}\\
=(-1)^{m}(q;q^{2})_{m}q^{m(m-1)}h_{m}(2x^{2}-1|q^{-2}),\label{s3}\\
=(q;q^{2})_{m}\sum_{j=0}^{m}(-1)^{j}q^{m(m-1)-2r(m-r)}\left[
\begin{array}
[c]{c}%
m\\
r
\end{array}
\right]  _{q^{2}}U_{2j}(x), \label{s4}%
\end{gather}
where $r=\lfloor(m-j)/2\rfloor$ in (\ref{s4}). Expressions with inverse powers
are interpreted through their combined polynomial continuation when needed.
\end{lemma}

\begin{proof}
For (\ref{QU}), put $y=2x^{2}-1$ and $e_{n}=h_{2n}(x|p)$. Elimination of the
odd indices in (\ref{hrec}) gives
\[
e_{n+1}=\bigl(2y+(1+p)p^{2n}\bigr)e_{n} -(1-p^{2n})(1-p^{2n-1})e_{n-1}.
\]
With $a_{n}=e_{n}/(p^{2};p^{2})_{n}$, $a_{-1}=0$, and $E(t)=\sum_{n\geq0}%
a_{n}t^{n}$, this is equivalent to
\[
(1-2yt+t^{2})E(t)=(1+t)(1+pt)E(p^{2}t).
\]
The formal series $D(t)=\sum_{k\geq0}(-t)^{k}/(p;p)_{k}$ satisfies
$D(p^{2}t)=(1+t)(1+pt)D(t)$. Hence $F=ED$ satisfies
\[
F(p^{2}t)=(1-2yt+t^{2})F(t),\qquad F(0)=1.
\]
For $F(t)=\sum f_{n}t^{n}$ we get $(1-p^{2n})f_{n}=2yf_{n-1}-f_{n-2}$, with
$f_{-1}=0$, $f_{0}=1$. Thus $(p^{2};p^{2})_{n}f_{n}=h_{n}(y|p^{2})$, proving
(\ref{QU}). This is a formal-series proof and does not require $|p|<1$.

To prove (\ref{s2}), multiply (\ref{genbn}) at $t$ and $-t$, and use
\[
v(x|t)v(x|-t)=v(y|t^{2}).
\]
The product is also $\sum_{m\geq0}t^{2m}b_{m}(y|q^{2})/(q^{2};q^{2})_{m}$.
Comparison of coefficients proves the odd cancellation and (\ref{s2}).
Equation (\ref{s3}) follows from (\ref{bdef}).

For (\ref{s1}), set $p=q^{-1}$ and $n=m-k$. Reversal of the finite products
gives
\[
\frac{(-1)^{n}b_{2n}(x|q)q^{-n^{2}+k(k-3)/2}} {(q;q)_{k}(q^{2};q^{2})_{n}}
=p^{2m}\frac{(-1)^{k}h_{2m-2k}(x|p)}{(p;p)_{k}(p^{2};p^{2})_{m-k}}.
\]
Now apply (\ref{QU}) and $p^{2m}/(p^{2};p^{2})_{m}=(-1)^{m}q^{m(m-1)}%
/(q^{2};q^{2})_{m}$. Finally, use the finite Fourier formula
\[
h_{m}(\cos\phi|Q)=\sum_{r=0}^{m} \left[
\begin{array}
[c]{c}%
m\\
r
\end{array}
\right]  _{Q} e^{i(m-2r)\phi}%
\]
with $Q=q^{-2}$ and $\phi=2\theta$. Pair the opposite Fourier frequencies and
use $U_{2j}(\cos\theta)-U_{2j-2}(\cos\theta)=2\cos(2j\theta)$. The paired
coefficients are indexed by $r=\lfloor(m-j)/2\rfloor$; (\ref{q-1bin}) then
gives (\ref{s4}).
\end{proof}

\begin{proposition}
[Partial-fraction identities]\label{partial} For $n\geq1$ and parameters away
from poles,
\begin{align}
\frac{(q;q)_{n-1}}{(a;q)_{n}}  &  =\sum_{j=0}^{n-1}\frac{(-1)^{j}%
q^{\binom{j+1}2}}{1-aq^{j}} \left[
\begin{array}
[c]{c}%
n-1\\
j
\end{array}
\right]  _{q},\label{odw1}\\
\frac{(q;q)_{n-1}}{\prod_{j=0}^{n-1}v(x|tq^{j})}  &  =\sum_{j=0}^{n-1}%
(-1)^{j}q^{\binom{j+1}2} \left[
\begin{array}
[c]{c}%
n-1\\
j
\end{array}
\right]  _{q} \frac{1-t^{2}q^{2j}}{(t^{2}q^{j};q)_{n} v(x|tq^{j}%
)},\label{odw2}\\
\frac{(q;q)_{n-1}}{\prod_{j=0}^{n-1}l(x|tq^{j})}  &  =\sum_{j=0}^{n-1}%
(-1)^{j}q^{\binom{j+1}2} \left[
\begin{array}
[c]{c}%
n-1\\
j
\end{array}
\right]  _{q} \frac{1-t^{2}q^{2j}}{(t^{2}q^{j};q)_{n} l(x|tq^{j})}.
\label{odwr3}%
\end{align}

\end{proposition}

\begin{proof}
For distinct poles, multiply the desired scalar identity by $1-aq^{j}$ and put
$a=q^{-j}$ to obtain the coefficient in (\ref{odw1}). For (\ref{odw2}), regard
each $v(x|tq^{j})$ as a linear polynomial in $x$. At its root $x=(tq^{j}%
+(tq^{j})^{-1})/2$,
\[
v(x|tq^{r})=(1-q^{r-j})(1-t^{2}q^{r+j})\quad(r\neq j).
\]
Taking the product of these factors yields the coefficient on the right of
(\ref{odw2}). Both sides are proper rational functions of $x$ with these
simple poles, so they are equal. Equation (\ref{odwr3}) is (\ref{odw2}) with
$x$ replaced by $2x^{2}-1$. Continuation covers coalescing or removable
specializations. A finite scalar version also appears in the proof of
Proposition 2.1 of the preprint in \cite{OR}.
\end{proof}

\begin{proposition}
[A specialization of Andrews' terminating sum]\label{Watson} For $n\geq0$ and
generic parameters,
\begin{equation}
\sum_{j=0}^{n}(-1)^{j}q^{\binom{n-j}2} \left[
\begin{array}
[c]{c}%
n\\
j
\end{array}
\right]  _{q} \frac{(a^{2};q^{2})_{j}}{(a^{2};q)_{j}} =\left\{
\begin{array}
[c]{ll}%
0, & n\text{ odd},\\
\displaystyle q^{\binom{2k}2}a^{2k} \frac{(q;q^{2})_{k}}{(a^{2}q;q^{2})_{k}%
}, & n=2k.
\end{array}
\right.  \label{id1}%
\end{equation}

\end{proposition}

\begin{proof}
Andrews' terminating $q$-Watson sum \cite{Andrews76}, in the form of DLMF
17.7.9 \cite{NISTT}, is
\begin{equation}
{}_{4}\phi_{3}\left(
\begin{array}
[c]{c}%
q^{-n},Aq^{n},c,-c\\
\sqrt{Aq},-\sqrt{Aq},c^{2}%
\end{array}
;q,q\right)  =\left\{
\begin{array}
[c]{ll}%
0, & n\text{ odd},\\
\displaystyle c^{2k}\frac{(q,Aq/c^{2};q^{2})_{k}}{(Aq,c^{2}q;q^{2})_{k}}, &
n=2k.
\end{array}
\right.  \label{pomid}%
\end{equation}
Set $A=0$, $c=a$, multiply by $q^{\binom n2}$, and use
\[
\frac{(q^{-n};q)_{j}}{(q;q)_{j}} =(-1)^{j}q^{-nj+\binom j2} \left[
\begin{array}
[c]{c}%
n\\
j
\end{array}
\right]  _{q}, \quad\binom n2-nj+\binom j2+j=\binom{n-j}2.
\]
This gives (\ref{id1}).
\end{proof}

\begin{corollary}
For $|q|<1$, $|t|<1$, and generic $a$,
\begin{equation}
(-t;q)_{\infty}\,{}_{2}\phi_{1}\left(
\begin{array}
[c]{c}%
-a,a\\
a^{2}%
\end{array}
;q,-t\right)  ={}_{0}\phi_{1}\left(
\begin{array}
[c]{c}%
-\\
a^{2}q
\end{array}
;q^{2},a^{2}t^{2}q\right)  . \label{transform}%
\end{equation}

\end{corollary}

\begin{proof}
Multiply (\ref{id1}) by $t^{n}/(q;q)_{n}$ and sum over $n$. The left-hand side
factors into Euler's series for $(-t;q)_{\infty}$ and the displayed ${}%
_{2}\phi_{1} $. For $n=2k$, division by $(q;q)_{2k}$ cancels $(q;q^{2})_{k}$;
the resulting term is
\[
\frac{q^{2k(k-1)}(a^{2}t^{2}q)^{k}}{(q^{2};q^{2})_{k}(a^{2}q;q^{2})_{k}},
\]
which is the stated ${}_{0}\phi_{1}$ series. This is a generating-function
consequence of a classical summation.
\end{proof}

\section{Chebyshev expansions of finite and infinite products}

\label{sec:chebyshev}

We now calculate the coefficients needed to normalize the product weights. The
reciprocal products are treated first, followed by the direct quadratic-factor
product. The resulting formulas are also used to compare Chebyshev expansions
with expansions in the auxiliary family $b_{n}$.

\begin{corollary}
\label{rozw} For $x\in[-1,1]$, $|q|,|t|<1$, and $n\geq1$,
\begin{align}
\frac{(q;q)_{n-1}}{\prod_{j=0}^{n-1}v(x|tq^{j})}  &  =\sum_{k\geq0}t^{k}%
U_{k}(x)u_{k,n}(t|q),\label{ODW1}\\
\frac{(q;q)_{n-1}}{\prod_{j=0}^{n-1}l(x|tq^{j})}  &  =\sum_{k\geq0}t^{k}%
U_{2k}(x)\chi_{k,n}(t|q), \label{ODW2}%
\end{align}
where
\begin{align}
u_{k,n}(t|q)  &  =\sum_{j=0}^{n-1}(-1)^{j}q^{\binom j2+j(k+1)} \left[
\begin{array}
[c]{c}%
n-1\\
j
\end{array}
\right]  _{q} \frac{1-t^{2}q^{2j}}{(t^{2}q^{j};q)_{n}},\label{ukn}\\
\chi_{k,n}(t|q)  &  =\sum_{j=0}^{n-1}(-1)^{j}q^{\binom j2+j(k+1)} \left[
\begin{array}
[c]{c}%
n-1\\
j
\end{array}
\right]  _{q} \frac{1-tq^{j}}{(t^{2}q^{j};q)_{n}}. \label{chkn}%
\end{align}
The corresponding infinite-product formulas are
\begin{align}
\frac{(q;q)_{\infty}}{\prod_{j\geq0}v(x|tq^{j})}  &  =\sum_{k\geq0}t^{k}%
U_{k}(x)u_{k}(t|q),\label{Uinf}\\
\frac{(q;q)_{\infty}}{\prod_{j\geq0}l(x|tq^{j})}  &  =\sum_{k\geq0}t^{k}%
U_{2k}(x)\chi_{k}(t|q), \label{Chinf}%
\end{align}
with
\begin{align}
u_{k}(t|q)  &  =\frac1{(t^{2};q)_{\infty}}\sum_{j\geq0} \frac{(-1)^{j}%
q^{\binom j2+j(k+1)}(1-t^{2}q^{2j})(t^{2};q)_{j}}{(q;q)_{j}},\label{uk}\\
\chi_{k}(t|q)  &  =\frac1{(t^{2};q)_{\infty}}\sum_{j\geq0} \frac
{(-1)^{j}q^{\binom j2+j(k+1)}(1-tq^{j})(t^{2};q)_{j}}{(q;q)_{j}}. \label{chik}%
\end{align}

\end{corollary}

\begin{proof}
Insert (\ref{Ugen}) in Proposition \ref{partial}. For the second expansion use
$(1-t^{2}q^{2j})/(1+tq^{j})=1-tq^{j}$. For fixed $j$, the Gaussian coefficient
tends to $1/(q;q)_{j}$ as $n\longrightarrow\infty$. Finite products and their
reciprocals are uniformly bounded on compact subsets of $|t|<1$; the summands
are bounded by a constant times $|q|^{j(j-1)/2+j}$. These estimates, together
with $|U_{k}(x)|\leq k+1$, justify the limits, interchanges, and absolute
uniform convergence on the real interval. At $q=0$, the formulas are read by
continuity or directly from the products.
\end{proof}

\begin{remark}
[Identification with standard functions]\label{Bessel-ident} For $|a|<1$
define
\begin{equation}
F_{k}(a)=\frac1{(a;q)_{\infty}}\sum_{j\geq0} \frac{(-1)^{j}q^{\binom
j2+j(k+1)}(a;q)_{j}}{(q;q)_{j}}.
\end{equation}
Two applications of Euler's identities give
\begin{equation}
F_{k}(a)=(q;q)_{\infty}\sum_{r\geq0}\frac{a^{r}}{(q;q)_{r}(q;q)_{k+r}}
=\frac{(q;q)_{\infty}}{(q;q)_{k}} {}_{2}\phi_{1}\left(
\begin{array}
[c]{c}%
0,0\\
q^{k+1}%
\end{array}
;q,a\right)  . \label{F}%
\end{equation}
Consequently,
\begin{align}
u_{k}(t|q)  &  =F_{k}(t^{2})-t^{2}F_{k+2}(t^{2})\nonumber\\
&  =\frac{(q;q)_{\infty}}{(q;q)_{k}} {}_{2}\phi_{1}\left(
\begin{array}
[c]{c}%
0,0\\
q^{k+2}%
\end{array}
;q,qt^{2}\right)  ,\label{u-simple}\\
\chi_{k}(t|q)  &  =F_{k}(t^{2})-tF_{k+1}(t^{2}). \label{chi-simple}%
\end{align}
For the second equality in (\ref{u-simple}), compare coefficients to get
$F_{k}(a)-aF_{k+2}(a)=(1-q^{k+1})F_{k+1}(aq)$. In the normalization of
\cite{OR}, Definition 3.1 of the preprint,
\begin{equation}
I_{k}^{(1)}(2t;q)=\frac{t^{k}}{(q;q)_{k}} {}_{2}\phi_{1}\left(
\begin{array}
[c]{c}%
0,0\\
q^{k+1}%
\end{array}
;q,t^{2}\right)  .
\end{equation}
Thus $F_{k}(t^{2})=(q;q)_{\infty}t^{-k}I_{k}^{(1)}(2t;q)$. Both $u_{k}$ and
$\chi_{k}$ are combinations of established modified Jackson $q$-Bessel
functions. The displayed coefficient recurrence is the corresponding
specialization of \cite{OR}, Proposition 3.2, equation (21) of the preprint.
The apparent powers $t^{-k}$ are interpreted by continuity at $t=0$.
\end{remark}

\begin{proposition}
[A product expansion]\label{parzyste} For $0<|Q|<1$ and arbitrary complex $a$,
define
\begin{align}
A_{n}(a;Q)  &  =a^{n}Q^{n(n-1)/2}\sum_{r\geq0} \frac{a^{2r}Q^{r(r+n-1)}%
}{(Q;Q)_{r}(Q;Q)_{n+r}}\label{An}\\
&  =\frac{a^{n}Q^{n(n-1)/2}}{(Q;Q)_{n}} {}_{0}\phi_{1}\left(
\begin{array}
[c]{c}%
-\\
Q^{n+1}%
\end{array}
;Q,a^{2}Q^{n}\right)  .\nonumber
\end{align}
Then
\begin{equation}
\prod_{k\geq0}l(x|aQ^{k}) =\sum_{n\geq0}(-1)^{n}\bigl(A_{n}(a;Q)+A_{n+1}%
(a;Q)\bigr)U_{2n}(x). \label{lnaU2n}%
\end{equation}
This expansion converges locally uniformly for complex $x,a$. There is also
the auxiliary-family expansion
\begin{equation}
\prod_{k\geq0}l(x|\beta^{2}q^{2k}) =(-\beta^{2}/q;q)_{\infty}\sum_{n\geq
0}\frac{(-1)^{n}\beta^{2n}q^{-n^{2}}}{(q^{2};q^{2})_{n}}b_{2n}(x|q),
\quad|\beta|^{2}<|q|<1. \label{lnab2n}%
\end{equation}
The latter converges absolutely and uniformly for $x\in[-1,1]$.
\end{proposition}

\begin{proof}
For $x=\cos\theta$ put $z=e^{2i\theta}$. The product in (\ref{lnaU2n}) is
$(az;Q)_{\infty}(a/z;Q)_{\infty}$. Multiplication of the two Euler series
shows that its Laurent coefficient at $z^{n}$ is $f_{n}=(-1)^{n}A_{n}(a;Q)$
for $n\geq0$, and $f_{-n}=f_{n}$. Since $U_{2n}(\cos\theta)=\sum_{j=-n}%
^{n}z^{j}$, the Chebyshev coefficient is $f_{n}-f_{n+1}$. This proves
(\ref{lnaU2n}). The remaining sum in (\ref{An}), after the prefactor is
removed, is bounded uniformly in $n$ by a constant times $\sum_{r\geq
0}|a|^{2r}|Q|^{r(r-1)}$. Hence
\[
|A_{n}(a;Q)|\leq C|a|^{n}|Q|^{n(n-1)/2}.
\]
This justifies the Fourier operations and local uniform convergence, since the
Chebyshev polynomials grow at most exponentially on compact sets.

For (\ref{lnab2n}), insert (\ref{s1}) in $\sum_{m\geq0}\beta^{2m}%
S_{m}(x|q)/(q;q)_{2m}$ and put $n=m-k$. The sum factors into the auxiliary
series in (\ref{lnab2n}) and
\[
\sum_{k\geq0}\frac{\beta^{2k}q^{k(k-3)/2}}{(q;q)_{k}} =(-\beta^{2}%
/q;q)_{\infty}.
\]
To justify the rearrangement, the finite Fourier formula gives
\[
q^{-n(n-1)}b_{2n}(\cos\theta|q) =\sum_{j=-n}^{n}q^{j^{2}} \left[
\begin{array}
[c]{c}%
2n\\
n-j
\end{array}
\right]  _{q} e^{2ij\theta}.
\]
Its absolute value is bounded independently of $n,\theta$ for fixed $|q|<1$.
The double series is therefore absolutely convergent when $|\beta|^{2}<|q|$.
\end{proof}

\begin{remark}
[The restricted convergence is necessary]At $x=0$,
\[
b_{2n}(0|q)=q^{n(n-1)}(q;q^{2})_{n}.
\]
The $n$th summand of (\ref{lnab2n}), including its prefactor, is
\[
(-\beta^{2}/q;q)_{\infty}(-\beta^{2}/q)^{n} \frac{(q;q^{2})_{n}}{(q^{2}%
;q^{2})_{n}}.
\]
When the prefactor is nonzero, these terms do not tend to zero if $|\beta
|^{2}\geq|q|$. Thus the restriction $|\beta|^{2}<|q|$ cannot in general be
dropped from (\ref{lnab2n}). At $q=0$, direct evaluation instead gives
\begin{equation}
\prod_{k\geq0}l(x|a0^{k})=(1+a+a^{2})U_{0}(x)-aU_{2}(x), \label{prod-qzero}%
\end{equation}
where the product means $l(x|a)$ followed by factors equal to one. The
auxiliary expansion is not asserted at $q=0$.
\end{remark}

\begin{remark}
[Durfee rectangles and theta specializations]\label{Durfee} For $d\geq0$ and
$|q|<1$, the classical Durfee-rectangle identity is
\begin{equation}
\sum_{r\geq0}\frac{q^{r(r+d)}}{(q;q)_{r}(q;q)_{r+d}} =\frac1{(q;q)_{\infty}}.
\label{spec-Durfee}%
\end{equation}
It follows by decomposing a partition at its maximal $r$ by $(r+d)$ rectangle;
see \cite{Andrews1999,Gessel84} for the partition-theoretic background. With
our two-argument notation for $A_{n}$, it gives
\begin{equation}
A_{n}(q;q)+A_{n+1}(q;q)=\frac{q^{n(n+1)/2}}{(q;q)_{\infty}}. \label{Aspecial}%
\end{equation}
Indeed, put the two sums over the common denominator $(q;q)_{r}(q;q)_{n+r+1}$;
their numerators combine to $q^{r(r+n+1)}$. Apply (\ref{spec-Durfee}) with
$d=n+1$.

Another specialization follows directly from Jacobi's triple product, DLMF
17.8.1:
\[
\sum_{j\in\mathbb{Z}}(-w)^{j}Q^{j(j-1)/2} =(Q;Q)_{\infty}(w;Q)_{\infty
}(Q/w;Q)_{\infty}.
\]
For $D(q)=(q^{2};q^{2})_{\infty}$,
\begin{align}
\prod_{k\geq0}l(x|q^{2k+1})  &  =\frac1{D(q)}\sum_{j\in\mathbb{Z}}%
(-1)^{j}q^{j^{2}}z^{j}, \quad x=\cos\theta,\ z=e^{2i\theta}%
,\label{theta-fourier}\\
&  =\sum_{n\geq0}\frac{(-1)^{n}(q^{n^{2}}+q^{(n+1)^{2}})}{D(q)}U_{2n}(x).
\label{theta-C}%
\end{align}
The Chebyshev product expansion therefore includes the specialization
$\beta^{2}=q$ in (\ref{lnab2n}); its convergence does not depend on the
additional restriction imposed on that auxiliary-family expansion. For
$0<Q<1$, the coefficients in (\ref{An}) can themselves be identified with the
modified Jackson function of the second kind:
\[
A_{n}(a;Q)=Q^{n^{2}/2}I_{n}^{(2)}(2a/\sqrt Q;Q).
\]
This follows by substituting Definition 3.1 of \cite{OR}. The branch-free
series (\ref{An}) is preferable for general complex bases.
\end{remark}

\section{Finite reciprocal products and their orthogonal polynomials}

\label{sec:finite}

The generalized Kesten--McKay family studied in \cite{Szab-Kes} allows
unrelated parameters. Here we specialize them to a geometric progression. For
$n\geq0$ define
\begin{align}
f_{K_{n}}(x|\beta,q)  &  =K_{n}(\beta,q)\rho(x) \left(  \prod_{j=0}%
^{n-1}v(x|\beta q^{j})\right)  ^{-1},\label{fKn}\\
f_{H_{n}}(x|\beta,q)  &  =H_{n}(\beta,q)\rho(x) \left(  \prod_{j=0}%
^{n-1}l(x|\beta q^{j})\right)  ^{-1}. \label{fHn}%
\end{align}
For $n=0$, both densities equal $\rho$ and both constants are one. For the
real parameters specified in Section \ref{sec:notation}, the denominators are
strictly positive on the interval, so the normalizing constants exist and are positive.

\begin{theorem}
[Normalization and Chebyshev moments]\label{finite} For $n\geq1$,
\begin{equation}
K_{n}=\frac{(q;q)_{n-1}}{u_{0,n}(\beta|q)},\qquad H_{n}=\frac{(q;q)_{n-1}%
}{\chi_{0,n}(\beta|q)}. \label{KnHn}%
\end{equation}
Define
\begin{equation}
B_{n,k}=\frac{u_{k,n}(\beta|q)}{u_{0,n}(\beta|q)},\qquad C_{n,k}=\frac
{\chi_{k,n}(\beta|q)}{\chi_{0,n}(\beta|q)}. \label{BC}%
\end{equation}
Then
\begin{align}
f_{K_{n}}(x|\beta,q)  &  =\rho(x)\sum_{k\geq0}\beta^{k}B_{n,k}U_{k}%
(x),\label{Unj}\\
f_{H_{n}}(x|\beta,q)  &  =\rho(x)\sum_{k\geq0}\beta^{k}C_{n,k}U_{2k}%
(x),\label{expH}\\
\int_{-1}^{1}U_{m}(x)f_{K_{n}}(x|\beta,q)\,dx  &  =\beta^{m}B_{n,m}%
,\label{Kmoment}\\
\int_{-1}^{1}U_{m}(x)f_{H_{n}}(x|\beta,q)\,dx  &  =\left\{
\begin{array}
[c]{ll}%
0, & m\text{ odd},\\
\beta^{m/2}C_{n,m/2}, & m\text{ even}.
\end{array}
\right.  \label{Hmoment}%
\end{align}
In particular, $B_{n,0}=C_{n,0}=1$.
\end{theorem}

\begin{proof}
Integrate (\ref{ODW1}) and (\ref{ODW2}) against $\rho(x)\,dx$. Only the
$U_{0}$ term remains. This proves (\ref{KnHn}); substitution and (\ref{Uorth})
give the other formulas.
\end{proof}

\begin{proposition}
[Elementary symmetric coefficients]\label{symm} Let $S_{k}^{(N)}$ denote the
elementary symmetric polynomial of degree $k$ in $N$ variables, with
$S_{0}^{(N)}=1$. Then
\begin{equation}
S_{k}^{(n)}(\beta,\beta q,\ldots,\beta q^{n-1}) =\beta^{k}q^{\binom k2}\left[
\begin{array}
[c]{c}%
n\\
k
\end{array}
\right]  _{q}. \label{symm1}%
\end{equation}
For the $2n$-entry list $(\sqrt a,-\sqrt a,\sqrt a q^{1/2},-\sqrt a
q^{1/2},\ldots, \sqrt a q^{(n-1)/2},-\sqrt a q^{(n-1)/2})$,
\begin{equation}
S_{2k}^{(2n)}=(-a)^{k}q^{\binom k2} \left[
\begin{array}
[c]{c}%
n\\
k
\end{array}
\right]  _{q},\qquad S_{2k+1}^{(2n)}=0. \label{symm2}%
\end{equation}
These formulas are independent of the consistent choices of square roots.
\end{proposition}

\begin{proof}
Compare coefficients of $z$ in $\prod_{j=0}^{n-1}(1+\beta q^{j}z)=(-\beta
z;q)_{n}$ for (\ref{symm1}). For (\ref{symm2}) pair the factors to get
$\prod_{j=0}^{n-1}(1-aq^{j}z^{2})=(az^{2};q)_{n}$. Both are finite
$q$-binomial identities.
\end{proof}

\begin{theorem}
[Bernstein--Szeg\H{o} specialization]\label{OP} An orthogonal polynomial of
degree $m$ for $f_{K_{n}}$, with leading coefficient $2^{m}$, is, for $m\geq
n$,
\begin{equation}
P_{m}^{(n)}(x|\beta,q)=\sum_{j=0}^{n}(-1)^{j}\beta^{j}q^{\binom j2} \left[
\begin{array}
[c]{c}%
n\\
j
\end{array}
\right]  _{q} U_{m-j}(x). \label{Pm}%
\end{equation}
In this normalization,
\begin{equation}
2xP_{m}^{(n)}=P_{m+1}^{(n)}+P_{m-1}^{(n)},\qquad m\geq n+1. \label{Prec}%
\end{equation}
For $f_{H_{n}}$, an orthogonal polynomial of degree $m$ is
\begin{equation}
Q_{m}^{(n)}(x|\beta,q)=\sum_{j=0}^{n}(-1)^{j}\beta^{j}q^{\binom j2} \left[
\begin{array}
[c]{c}%
n\\
j
\end{array}
\right]  _{q} U_{m-2j}(x), \quad m\geq\max(0,2n-2). \label{Qm}%
\end{equation}
Negative indices here have the convention stated after (\ref{Uorth}). In
particular, when $n=1$, $Q_{0}^{(1)}=1+\beta$, not one; it can be rescaled to
make the constant polynomial one. For $m\geq2n$ the leading coefficient of
(\ref{Qm}) is $2^{m}$ and
\begin{equation}
2xQ_{m}^{(n)}=Q_{m+1}^{(n)}+Q_{m-1}^{(n)},\qquad m\geq2n+1. \label{Qrec}%
\end{equation}
The lower-degree polynomials not covered by these displays are obtained by
Gram--Schmidt or by Proposition \ref{coeff} below.
\end{theorem}

\begin{proof}
We recall the one-variable Bernstein--Szeg\H{o} construction; see
\cite{Szego39,GI}. Let $h(z)=\sum_{j=0}^{d}h_{j}z^{j}$, with real
coefficients, $h_{0}=1$, and no zeros in $|z|\leq1$. Put
\[
R_{m}(x)=\sum_{j=0}^{d}h_{j}U_{m-j}(x) =\frac{z^{m+1}h(z^{-1})-z^{-m-1}%
h(z)}{z-z^{-1}}, \quad x=(z+z^{-1})/2.
\]
For $0\leq k<m$, changing $x=\cos\theta$ and combining the two half-circle
integrals gives
\[
\int_{-1}^{1} R_{m}(x)U_{k}(x)\frac{\rho(x)}{|h(e^{i\theta})|^{2}}\,dx
=\frac{i}{2\pi}\int_{|z|=1} \frac{z^{m+k+1}-z^{m-k-1}}{h(z)}\,dz=0.
\]
The last integrand is analytic in the disk. This proves orthogonality to every
polynomial of lower degree, rather than only to the constant.

For $P_{m}$ take $h(z)=(\beta z;q)_{n}$, and for $Q_{m}$ take $h(z)=(\beta
z^{2};q)_{n}$. Their squared moduli on the unit circle are respectively the
two denominators in (\ref{fKn}) and (\ref{fHn}). They are stable because
$|\beta q^{j}|<1$. The finite $q$-binomial theorem gives their coefficients.
The indicated ranges ensure degree $m$. In (\ref{Qm}), only the possible
$U_{-1}$ and $U_{-2}$ terms need attention at the lower boundary; for $n=1,m=0
$ the result is $1+\beta\neq0$. The recurrences follow term by term once all
three polynomials are in the stated explicit ranges.
\end{proof}

\begin{remark}
Equations (\ref{Qm}) and (\ref{Qrec}) are consistent with the generalized
Kesten--McKay construction in \cite{Szab-Kes}. The paired specialization of
the elementary symmetric coefficients is given in Proposition \ref{symm}.
\end{remark}

\begin{proposition}
[Connection coefficients from a modified measure]\label{coeff} Let $\mu$ be a
probability measure on the real line with all moments and infinite support,
and let $r_{n}$ be real orthogonal polynomials with $\deg r_{n}=n$ and
$r_{0}=1$. Write
\[
r_{k}(x)r_{j}(x)=\sum_{m=|k-j|}^{k+j}\alpha_{k,j,m}r_{m}(x),\qquad
\widehat{r}_{m}=\int r_{m}(x)^{2}\,d\mu(x).
\]
Let $\nu\ll\mu$ be a probability measure with infinite support and assume
explicitly that
\[
\frac{d\nu}{d\mu}=\sum_{m\geq0}d_{m}r_{m}\quad\hbox{in }L^{2}(\mu).
\]
For the normalization $c_{n,n}=1$, the polynomial $p_{n}=\sum_{j=0}^{n}%
c_{n,j}r_{j}$ is orthogonal with respect to $\nu$ if and only if
\begin{equation}
\sum_{j=0}^{n}c_{n,j}\sum_{m=|k-j|}^{k+j}\alpha_{k,j,m}d_{m}\widehat{r}%
_{m}=0,\qquad0\leq k<n. \label{connection}%
\end{equation}
These equations determine its remaining coefficients uniquely.
\end{proposition}

\begin{proof}
Taking inner products in the assumed $L^{2}$ expansion gives $\int r_{m}%
\,d\nu=d_{m}\widehat{r}_{m}$. Integrating the finite linearization formula
therefore gives $\int r_{k}r_{j}\,d\nu=\sum_{m}\alpha_{k,j,m}d_{m}%
\widehat{r}_{m}$. The required orthogonality equations are exactly
(\ref{connection}). The Gram matrix is positive definite because $\nu$ has
infinite support, so the normalized system has a unique solution.
\end{proof}

\begin{remark}
This is the standard Gram-matrix construction, consistent with the methods of
\cite{Szablowski2010(1),Szab13}. Square integrability of a Radon--Nikodym
derivative alone does not imply an expansion in polynomials unless
completeness is also known; this is why the expansion is assumed explicitly.
On a compact interval with infinite support, polynomial completeness is
available. For $r_{n}=U_{n}$,
\[
U_{k}U_{j}=\sum_{r=0}^{\min(k,j)}U_{k+j-2r},\qquad\widehat{r}_{m}=1.
\]
Only the indices with the parity of $k+j$ occur. Thus the Gram entry in
(\ref{connection}) is $\sum_{r=0}^{\min(k,j)}d_{k+j-2r}$.
\end{remark}

\section{Infinite products and normalized densities}

\label{sec:infinite}

For the real parameter range of Section \ref{sec:notation}, define
\begin{align}
f_{K}(x|\beta,q)  &  =\frac{K(\beta,q)\rho(x)}{\prod_{j\geq0}v(x|\beta q^{j}%
)},\label{fK}\\
f_{H}(x|\beta,q)  &  =\frac{H(\beta,q)\rho(x)}{\prod_{j\geq0}l(x|\beta q^{j}%
)},\label{fH}\\
f_{W}(x|\beta,q)  &  =W(\beta,q)\rho(x)\prod_{j\geq0}l(x|\beta q^{j}).
\label{fW}%
\end{align}
The products and their reciprocals are positive and bounded on the interval
for each fixed admissible pair. Their normalized densities are the uniform
limits of the corresponding finite normalized products after division by
$\rho$.

\begin{theorem}
[The reciprocal linear-factor product]\label{Kinf} For $m\geq0$ put
\begin{equation}
J_{m}(\beta,q)=\sum_{r\geq0}\frac{(q\beta^{2})^{r}}{(q;q)_{r}(q^{m+2};q)_{r}}
={}_{2}\phi_{1}\left(
\begin{array}
[c]{c}%
0,0\\
q^{m+2}%
\end{array}
;q,q\beta^{2}\right)  . \label{Jm}%
\end{equation}
Then
\begin{align}
K(\beta,q)  &  =J_{0}(\beta,q)^{-1}=\frac{(q;q)_{\infty}}{u_{0}(\beta
|q)}\label{Knorm}\\
&  =\frac{(q;q)_{\infty}(\beta^{2};q)_{\infty}} {\displaystyle\sum_{j\geq
0}\frac{(-1)^{j}q^{\binom{j+1}2}(1-\beta^{2}q^{2j})(\beta^{2};q)_{j}%
}{(q;q)_{j}}},\nonumber\\
f_{K}(x|\beta,q)  &  =\rho(x)\sum_{m\geq0} \beta^{m}\frac{u_{m}(\beta
|q)}{u_{0}(\beta|q)}U_{m}(x)\label{Un}\\
&  =\rho(x)K(\beta,q)\sum_{m\geq0}\frac{\beta^{m}}{(q;q)_{m}}h_{m}%
(x|q)\label{hn}\\
&  =\rho(x)\sum_{m\geq0}\frac{\beta^{m}}{(q;q)_{m}} \frac{J_{m}(\beta
,q)}{J_{0}(\beta,q)}U_{m}(x). \label{DK}%
\end{align}
In particular,
\begin{equation}
\int_{-1}^{1}U_{m}(x)f_{K}(x|\beta,q)\,dx =\frac{\beta^{m}}{(q;q)_{m}}%
\frac{J_{m}(\beta,q)}{J_{0}(\beta,q)}. \label{Kinf-moment}%
\end{equation}
If $f_{bh}(x|\beta,q)=f_{N}(x|q)/\prod_{j\geq0}v(x|\beta q^{j})$ is the
continuous big $q$-Hermite probability density, then also
\begin{equation}
f_{K}(x|\beta,q)=K(\beta,q) f_{bh}(x|\beta,q) \sum_{k\geq0}\frac{q^{k}%
}{(q;q)_{k}(q^{2};q)_{k}}h_{2k}(x|q). \label{h2n}%
\end{equation}
Here $(q^{2};q)_{k}$ has base $q$, not base $q^{2}$.
\end{theorem}

\begin{proof}
The first Chebyshev expansion and $K=(q;q)_{\infty}/u_{0}$ follow by
normalizing (\ref{Uinf}). Equation (\ref{hn}) is (\ref{genhn}) multiplied by
$\rho K$. For an independent coefficient calculation, the finite Fourier
formula gives
\begin{equation}
h_{n}(x|q)=\sum_{r=0}^{\lfloor n/2\rfloor} \left(  \left[
\begin{array}
[c]{c}%
n\\
r
\end{array}
\right]  _{q} -\left[
\begin{array}
[c]{c}%
n\\
r-1
\end{array}
\right]  _{q}\right)  U_{n-2r}(x). \label{hU}%
\end{equation}
For $n=m+2r$, the coefficient of $U_{m}$ is
\[
\left[
\begin{array}
[c]{c}%
m+2r\\
r
\end{array}
\right]  _{q} \frac{q^{r}(1-q^{m+1})}{1-q^{m+r+1}}.
\]
Insert this in (\ref{genhn}) and collect the coefficient of $U_{m}$. The
factorials reduce it to $\beta^{m}J_{m}(\beta,q)/(q;q)_{m}$. The constant
coefficient is $J_{0}$, which proves normalization and (\ref{DK}). These
manipulations are absolutely convergent on compact subsets of $|\beta|<1$.
Finally, (\ref{genh2n}) at $\gamma=q$ gives
\[
\left(  \prod_{j=1}^{\infty}l(x|q^{j})\right)  ^{-1} =(q;q)_{\infty}%
\sum_{k\geq0}\frac{q^{k}h_{2k}(x|q)}{(q;q)_{k}(q^{2};q)_{k}}.
\]
Combine this with (\ref{fN}) and the definition of $f_{bh}$ to get (\ref{h2n}).
\end{proof}

\begin{corollary}
[The reciprocal quadratic-factor product]The density $f_{H}$ has the
normalization and expansion
\begin{align}
H(\beta,q)  &  =\frac{(q;q)_{\infty}}{\chi_{0}(\beta|q)},\\
f_{H}(x|\beta,q)  &  =\rho(x)\sum_{k\geq0}\beta^{k} \frac{\chi_{k}(\beta
|q)}{\chi_{0}(\beta|q)}U_{2k}(x).
\end{align}
Its odd Chebyshev moments vanish, and its moment of $U_{2k}$ is $\beta^{k}%
\chi_{k}(\beta|q)/\chi_{0}(\beta|q)$.
\end{corollary}

\begin{proof}
Normalize (\ref{Chinf}) and use (\ref{Uorth}).
\end{proof}

\begin{theorem}
[The direct quadratic-factor product]\label{Winf} Use $A_{n}(\beta;q)$ from
(\ref{An}), with first argument $\beta$ and base $q$. Then
\begin{align}
W(\beta,q)  &  =\frac1{A_{0}(\beta;q)+A_{1}(\beta;q)},\\
f_{W}(x|\beta,q)  &  =\rho(x)\sum_{n\geq0}(-1)^{n} \frac{A_{n}(\beta
;q)+A_{n+1}(\beta;q)}{A_{0}(\beta;q)+A_{1}(\beta;q)}U_{2n}(x). \label{Wexp}%
\end{align}
The expansion is absolutely and uniformly convergent on $[-1,1]$. For $q=0$,
it reduces to
\begin{equation}
f_{W}(x|\beta,0)=\rho(x) \left(  1-\frac{\beta}{1+\beta+\beta^{2}}%
U_{2}(x)\right)  ,\qquad W(\beta,0)=\frac1{1+\beta+\beta^{2}}. \label{Wzero}%
\end{equation}

\end{theorem}

\begin{proof}
Apply (\ref{lnaU2n}) with $a=\beta$, $Q=q$, and integrate against
$\rho(x)\,dx$. Only the constant term survives. The $q=0$ case follows
directly from $l(x|\beta)$.
\end{proof}

\section*{Concluding remarks}

The geometric progression of the parameters gives explicit normalization and
moment formulas for the product weights considered here. The finite-product
coefficients $u_{k,n}$ and $\chi_{k,n}$ pass to the infinite-product
coefficients $u_{k}$ and $\chi_{k}$. For the reciprocal linear-factor product,
the series $J_{m}$ describe both normalization and all Chebyshev moments. For
the direct quadratic-factor product, the coefficients $A_{n}+A_{n+1}$ give the
corresponding description. Together, these formulas relate the normalized
densities to their polynomial and basic hypergeometric expansions.

The underlying general constructions remain those of Bernstein--Szeg\H{o} and
generalized Kesten--McKay theory, and the $q$-Bessel functions appearing in
the coefficients are the established functions of \cite{OR}. The explicit
geometric-parameter formulas and their finite-to-infinite passage are the
subject of the present paper. The comparison with the auxiliary-family
expansion also records an analytic distinction: the direct-product Chebyshev
expansion is valid beyond the domain in which the expansion (\ref{lnab2n})
converges. No limiting probability model at $q=1$ is asserted here.

\section*{Acknowledgement concerning AI assistance}

AI tools were used to assist with algebraic manipulations, to propose proofs
of auxiliary identities, and to revise the exposition. The author remains
responsible for the final statements, proofs, and references.

\end{document}